\documentclass[12pt]{amsart}
\usepackage{amsmath,amssymb,txfonts}
\numberwithin{equation}{section}
\usepackage{amssymb}
\usepackage{amsxtra}
\usepackage{amsthm, color}
\usepackage{txfonts}
\usepackage{graphicx}
\usepackage{times}

\usepackage{hyperref}
\allowdisplaybreaks
\usepackage{color}
\usepackage{xcolor}
\usepackage{pgf,tikz,pgfplots}
\usepackage{mathrsfs}
\usetikzlibrary{arrows}

\hypersetup{
        colorlinks   = true,
        citecolor    = blue,
        linkcolor    = blue,
        urlcolor     = blue
}

\makeatletter
\@namedef{subjclassname@1991}{Subject}
\@namedef{subjclassname@2000}{Subject}
\@namedef{subjclassname@2010}{Subject}
\@namedef{subjclassname@2020}{{\rm 2020} Mathematics Subject Classification}
\makeatother

\def\diam{{\mathop\mathrm{\,diam\,}}}

\def\r{\right}
\def\lf{\left}

\def\XXint#1#2#3{{\setbox0=\hbox{$#1{#2#3}{\int}$ }
\vcenter{\hbox{$#2#3$ }}\kern-.6\wd0}}

      \newcommand{\lt}[1]{[ {#1}] \lower.3ex\hbox{$_{t}$}}

\date{\today}

\newtheorem{theorem}{Theorem}[section]
\newtheorem{definition}[theorem]{Definition}

\newtheorem{remark}[theorem]{Remark}

\newtheorem{lemma}[theorem]{Lemma}

\begin{document}
	\title[Pointwise Multipliers for BMO Spaces Defined by Hausdorff Content]
	{Pointwise Multipliers for BMO Spaces Defined by Hausdorff Content}
	
	\author{Mingrui Xu}
	\address{School of Mathematics and Statistics,
		Fuzhou University,
		Fuzhou, Fujian 350108, People's Republic of China}
	\email{Xumrmath@126.com}
	
	\author{Chenglong Fang$^\ast$}
	\address{School of Mathematics and Statistics,
		Fuzhou University,
		Fuzhou, Fujian 350108, People's Republic of China}
	\email{clfang@fzu.edu.cn}
	
	\author{Liwen Cao}
	\address{School of Mathematics and Statistics,
		Fuzhou University,
		Fuzhou, Fujian 350108, People's Republic of China}
	\email{Caolwmath@126.com}
	
	\author{Zixing Zhuang}
	\address{School of Mathematics and Statistics,
		Fuzhou University,
		Fuzhou, Fujian 350108, People's Republic of China}
	\email{Zhuangzxmath@126.com}
	
	\thanks{Chenglong Fang is supported by the National Natural Science Foundation of China (\# 12501119) and the Fujian Provincial Natural Science Foundation Young Scientist Innovation Project (\# 2025J08035).}
	
	\thanks{$^\ast$ Corresponding author}
	
	\date{}
	
	
%28A12 (1980-now) Contents, measures, outer measures, capacities
%42B15 Multipliers for harmonic analysis in several variables
%42B35 (2000-now) Function spaces arising in harmonic analysis

	
\begin{abstract}
Let $\mathrm H_{\infty}^{\delta}$ be the modified dyadic Hausdorff
content of order $0<\delta\leq n$ on $\mathbb{R}^n$. A function $g$ is
a pointwise multiplier of $\mathrm{BMO}(\mathrm H_{\infty}^{\delta})$
if and only if it is $\mathrm H_{\infty}^{\delta}$-quasicontinuous, belongs to
$L^\infty(\mathrm H_{\infty}^{\delta})$, and satisfies
$$\sup_{a\in\mathbb{R}^n,\ r>0}(|\ln r|+\ln(2+|a|))
\inf_{c\in\mathbb{R}}\frac{1}{\mathrm H_{\infty}^{\delta}(Q(a,r))}
\int_{Q(a,r)}|g-c|d\mathrm H_{\infty}^{\delta}<\infty,$$
where $Q(a,r)$ denotes the cube centered at $a$ with side length $r$.
For $\delta=n$, this recovers the classical pointwise multiplier condition for $\mathrm{BMO}(\mathbb{R}^n)$.
\end{abstract}
	
	\maketitle
	
	\allowdisplaybreaks
	
	\section{Introduction}
	
	A function $g$ is a pointwise multiplier of a function space $X$ if
	$fg\in X$ for every $f\in X$.
	A central problem in multiplier theory is to translate the invariance of $X$ under
	multiplication by $g$ into sharp conditions on the size and oscillation of $g$, a theme closely related to product decompositions involving Hardy spaces \cite{Bonami2019, Bonami2012, Bonami2007, FangLiuJGA2023, FangLiuJGA2024, Liu2018, Yang2021}.
	For the classical space $\mathrm{BMO}(\mathbb{R}^n)$, Nakai and Yabuta
	\cite{NY1985} proved that a function $g$ is a pointwise multiplier of
	$\mathrm{BMO}(\mathbb{R}^n)$ if and only if $g\in L^{\infty}(\mathbb{R}^n)$ and
	\begin{align}\label{1-1}
		\sup_{a\in\mathbb{R}^n,r>0}
		\frac{|\ln r|+\ln(2+|a|)}{|Q(a,r)|}\int_{Q(a,r)}\lf|g(x)-\frac{1}{|Q(a,r)|}
		\int_{Q(a,r)}g(y)dy\r|dx<\infty,
	\end{align}
	where $Q(a,r)=a+[-r/2,r/2]^n$. The classical
	criterion therefore couples boundedness with a logarithmically weighted
	oscillation condition. Analogous multiplier characterizations have been
	developed for weighted BMO spaces on spaces of homogeneous type and for
	Campanato-type spaces; see Nakai and Yabuta \cite{NY1997}, Bonami et al.
	\cite{Bonami2019}, and Fang and Liu \cite{FangLiu2023}. For Zygmund classes, see \cite{Bonami2021}.
	
	To define the modified dyadic Hausdorff
	content, let
	$$\mathcal D(\mathbb{R}^n)
	:=\{2^k([0,1)^n+m): k\in\mathbb{Z},\ m\in\mathbb{Z}^n\}$$
	be the standard dyadic grid. For $\delta\in(0,n]$ and
	$E\subset\mathbb{R}^n$, the modified dyadic Hausdorff content of order
	$\delta$ is defined by
	$$\mathrm H_{\infty}^{\delta}(E)
	:=\inf\left\{\sum_j \ell(Q_j)^{\delta}:
	E\subset\left(\bigcup_j Q_j\right)^{\circ},
	\ Q_j\in\mathcal D(\mathbb{R}^n)\right\}.$$
	The infimum is taken over all finite or countable families of dyadic
	cubes, and $\ell(Q_j)$ denotes the side length of $Q_j$. We write
	$B(a,r)=\{x\in\mathbb{R}^n:|x-a|<r\}$ for the open ball.
	For $0<\delta<n$, the content is generally nonadditive.
	We use the Choquet integral throughout. Yang and Yuan \cite{YY2008} established basic properties
	of the modified dyadic content.
	Chen and Spector \cite{CS2024} developed a local theory of
	$\delta$-dimensional mean oscillation based on spherical Hausdorff
	content and proved a John--Nirenberg inequality. For the
	global space $\mathrm{BMO}(\mathrm H_{\infty}^{\delta})$, Fang, Liu and
	Zhang \cite{Fang2025} obtained characterizations in terms of
	quasicontinuity and Luxemburg integrability associated with convex and
	concave growth functions.
	
	Building on these results, this paper extends the characterization of pointwise multipliers of $\mathrm{BMO}(\mathbb R^n)$ to $\mathrm{BMO}(\mathrm H_{\infty}^{\delta})$ for $0<\delta\leq n$ (see Theorem~\ref{thm:main}). The main difficulty is
	that the Choquet average of a signed function need not be linear.
	The proof uses translation by constants to compare averages on nested
	cubes and estimates products through the infimum over constants.
	The closed graph theorem and iteration of the multiplication operator
	then yield an essential bound for the multiplier. Finally, uniform
	estimates for translated logarithmic functions recover the dependence
	on the center and side length of each cube.
	
	\begin{definition}\label{def:qc}
		A function $f:\mathbb{R}^n\to\mathbb{R}$ is called
		$\mathrm H_{\infty}^{\delta}$-quasicontinuous if, for each
		$\varepsilon>0$, there exists an open set $O_\varepsilon$ such that
		$\mathrm H_{\infty}^{\delta}(O_{\varepsilon})<\varepsilon$ and
		$f|_{\mathbb{R}^n\setminus O_{\varepsilon}}$ is continuous. For a
		subset of $\mathbb{R}^n$, continuity is understood relative to that
		subset.
	\end{definition}
	
	All functions are real-valued unless extended values are explicitly allowed.
	All cubes used to test mean oscillation have positive, finite side
	length and sides parallel to the coordinate axes.
	\begin{definition}\label{def:signed-choquet}\label{def:choquet}
		Let $\Omega\subset\mathbb{R}^n$. For every function
		$f:\Omega\to[0,\infty]$, define
		$$\int_{\Omega}fd\mathrm H_{\infty}^{\delta}
		=\int_0^{\infty}\mathrm H_{\infty}^{\delta}
		(\{x\in\Omega:f(x)>t\})dt.$$
		If $\mathrm H_{\infty}^{\delta}(\Omega)<\infty$ and
		$f:\Omega\to[-\infty,\infty]$, define the signed Choquet integral
		by the following formula whenever the two terms do not give rise
		to $\infty-\infty$.
		\begin{align*}
			\int_{\Omega}fd\mathrm H_{\infty}^{\delta}
			&:=\int_0^{\infty}\mathrm H_{\infty}^{\delta}(\{x\in\Omega:f(x)>t\})dt\\
			&\quad+\int_{-\infty}^0
			(\mathrm H_{\infty}^{\delta}(\{x\in\Omega:f(x)>t\})
			-\mathrm H_{\infty}^{\delta}(\Omega))dt.
		\end{align*}
		For nonnegative functions on sets of finite content the two definitions agree.
		We denote by $L^1_{\rm loc}(\mathbb{R}^n;\mathrm H_{\infty}^{\delta})$ the class of
		functions admitting a quasicontinuous representative for which
		$\int_Q|f|d\mathrm H_{\infty}^{\delta}<\infty$ on every test cube $Q$.
	\end{definition}
	
	\begin{remark}
		On a bounded cube $Q$,
		$0<\mathrm H_{\infty}^{\delta}(Q)<\infty$. If $E\subset Q$ and
		$f=2\chi_E-\chi_{Q\setminus E}$ on $Q$, then the positive and
		negative ranges of integration in Definition~\ref{def:signed-choquet} give
		$$\int_Qfd\mathrm H_{\infty}^{\delta}=2\mathrm H_{\infty}^{\delta}(E)+(\mathrm H_{\infty}^{\delta}(E)-\mathrm H_{\infty}^{\delta}(Q))=3\mathrm H_{\infty}^{\delta}(E)-\mathrm H_{\infty}^{\delta}(Q).$$
		In particular, the contribution from negative levels is
		$\mathrm H_{\infty}^{\delta}(E)-\mathrm H_{\infty}^{\delta}(Q)$, which need not equal $-\mathrm H_{\infty}^{\delta}(Q\setminus E)$.
		For comparison, if $\Omega=\mathbb{R}^n$ and $f\equiv0$, the integrand
		in the second term of the signed formula would be $\infty-\infty$
		for every $t<0$, whereas the nonnegative integral is zero.
		For $f(x)=-|x|$ on $\mathbb{R}^n$, the same level-set expression
		has the unambiguous extended value $-\infty$, as each negative
		superlevel set is a bounded ball. We only use signed integrals on
		sets of finite content.
	\end{remark}
	
	\begin{definition}\label{def:bmo}\label{def:Linfty}
		Let $\delta\in(0,n]$ and $Q=Q(a,r)$ denote the cube $a+[-r/2,r/2]^n$ for $a\in\mathbb{R}^n$ and $r>0$.
		\begin{enumerate}
			\item[(i)] The space $\mathrm{BMO}(\mathrm H_{\infty}^{\delta})$ consists
			of all $\mathrm H_{\infty}^{\delta}$-quasicontinuous functions $f$ that
			belong to $L^1_{\mathrm{loc}}(\mathbb{R}^n;\mathrm H_{\infty}^{\delta})$
			and satisfy
			$$\|f\|_{\mathrm{BMO}(\mathrm H_{\infty}^{\delta})}
			:=\sup_{Q}\inf_{c\in\mathbb{R}}
			\frac{1}{\mathrm H_{\infty}^{\delta}(Q)}
			\int_{Q}|f-c|d\mathrm H_{\infty}^{\delta}<\infty.$$
			\item[(ii)] The space $L^{\infty}(\mathrm H_{\infty}^{\delta})$ consists of all
			functions $f$ for which
			$$\|f\|_{L^{\infty}(\mathrm H_{\infty}^{\delta})}
			:=\inf\{t\geq0:\mathrm H_{\infty}^{\delta}
			(\{x\in\mathbb{R}^n:|f(x)|>t\})=0\}<\infty.$$
		\end{enumerate}
	\end{definition}
	
	Functions that agree outside a set of zero $\mathrm H_{\infty}^{\delta}$-content
	are identified. The covering definition gives open supersets of each
	null set with arbitrarily small content, so null modifications preserve
	quasicontinuity. Corresponding level sets differ by a null set and
	therefore have the same content by subadditivity. Constants remain
	distinct, as multiplication by $g$ must in particular act on $1$.
	Put $Q_*=Q(0,1)$ and
	\begin{align}\label{f-fqq}
		\|f\|_*:=\int_{Q_*}|f|d\mathrm H_{\infty}^{\delta}
		+\|f\|_{\mathrm{BMO}(\mathrm H_{\infty}^{\delta})}.
	\end{align}
	For a pointwise multiplier $g$, let $M_g$ denote the multiplication
	operator on $\mathrm{BMO}(\mathrm H_{\infty}^{\delta})$ defined by
	$(M_g f)(x)=g(x)f(x)$. Set
	$$\|M_g\|:=\sup_{\|f\|_*\leq 1}\|gf\|_*.$$
	This supremum is initially allowed to be infinite.
	Lemma~\ref{lem:banach} establishes completeness and
	Lemma~\ref{lem:closed-graph} gives automatic boundedness.
	
	The following result extends \eqref{1-1} to the full
	range $0<\delta\leq n$.
	
	\begin{theorem}\label{thm:main}
		Let $\delta\in(0,n]$.  A function $g$ is a pointwise multiplier on
		$\mathrm{BMO}(\mathrm H_{\infty}^{\delta})$ if and only if $g$ is
		$\mathrm H_{\infty}^{\delta}$-quasicontinuous,
		$g\in L^{\infty}(\mathrm H_{\infty}^{\delta})$ and
		$$\sup_{Q(a,r)}(|\ln r|+\ln(2+|a|))
		\inf_{c\in\mathbb{R}}\frac{1}{\mathrm H_{\infty}^{\delta}(Q(a,r))}
		\int_{Q(a,r)}|g-c|d\mathrm H_{\infty}^{\delta}<\infty.$$
	\end{theorem}
	
	\begin{remark}
		For $\delta=n$, the covering definition gives Lebesgue outer measure.
		The cost of any admissible cover dominates the outer measure.
		Conversely, an open set of finite volume is the disjoint union of
		its maximal half-open dyadic subcubes. They form an admissible cover,
		so outer regularity gives the reverse inequality.
		To see that the regularity requirement introduces no restriction in
		this case, fix $\varepsilon>0$ and a finite Lebesgue measurable function $f$. For each $m\geq1$,
		Lusin's theorem gives a compact $K_m\subset Q(0,2m)$ on which $f$
		is continuous, with $|Q(0,2m)\setminus K_m|<2^{-m}\varepsilon$.
		The open set $\bigcup_m(Q^\circ(0,2m)\setminus K_m)$ has volume
		less than $\varepsilon$. On its complement, continuity follows locally
		by taking $m$ large enough. Conversely, a quasicontinuous function
		is continuous on each of a sequence of closed sets whose union has
		null complement, hence is Lebesgue measurable. The signed integral
		of a locally integrable function on a cube then equals its Lebesgue
		integral by the level-set formula. For the Lebesgue average $g_Q^{\rm Leb}$,
		$$\inf_c\int_Q|g-c|dx\leq\int_Q\lf|g-\frac{1}{|Q|}
		\int_{Q}g(y)dy\r|dx\leq2\inf_c\int_Q|g-c|dx.$$
		Thus the criterion agrees with \eqref{1-1}.
	\end{remark}
	
A comparison of Choquet averages over nested cubes is presented in Section \ref{s2}. Subsequent to this, Section \ref{s3} proves the sufficiency of the main theorem, while Section \ref{s4} completes the proof of necessity.
	
For a cube $Q$, let $2Q$ be its concentric dilate of twice the side
length and $\ell(Q)$ denote the side length of $Q$.
Whenever the signed integral is finite,
$$f_Q:=\frac{1}{\mathrm H_{\infty}^{\delta}(Q)}
	\int_Qfd\mathrm H_{\infty}^{\delta}$$
will stand for the Choquet average of $f$ on $Q$. We use $\chi_E$ for
the indicator of a set $E$. Unless otherwise indicated, positive constants $c$ and $C$ depend only on $n$ and $\delta$ and may vary from line to line. We write $A\approx B$ if the two quantities
are comparable up to constants independent of the variables involved.
	
	\medskip
	
	\section{Preliminaries and Auxiliary Estimates}\label{s2}
	
	The following estimates relate the content of a cube to its side
	length. They allow comparison of averages without assuming translation
	invariance of the dyadic grid.
	\begin{lemma}\label{lem:content}
		Let $\delta\in(0,n]$ and $\ell(Q)$ be the side length of a cube $Q$.
		\begin{enumerate}
			\item[\rm (i)]
			If $E_1\subset E_2\subset\mathbb{R}^n$, then
			$\mathrm H_{\infty}^{\delta}(E_1)\leq\mathrm H_{\infty}^{\delta}(E_2)$.
			\item[\rm (ii)] If $\{E_i\}_{i=1}^{\infty}$ is a sequence of sets in $\mathbb{R}^n$, then $\mathrm H_{\infty}^{\delta}(\bigcup_{i=1}^{\infty}E_i)\leq\sum_{i=1}^{\infty}\mathrm H_{\infty}^{\delta}(E_i)$.
			\item[\rm (iii)] For any cube $Q$, there exist $c(n,\delta),C(n,\delta)>0$ independent of $Q$ such that
			$$c(n,\delta)\ell(Q)^{\delta}\leq\mathrm H_{\infty}^{\delta}(Q)\leq C(n,\delta)\ell(Q)^{\delta}.$$
			\item[\rm (iv)] For $s>0$,
			$\mathrm H_{\infty}^{\delta}(B(a,s))\leq C s^\delta$ and
			$\mathrm H_{\infty}^{\delta}(\{a\})=0$. Every set of zero content has
			open supersets of arbitrarily small content.
		\end{enumerate}
	\end{lemma}
	
\begin{proof}
		Parts (i) and (ii) follow by restricting the set to be covered and
		combining covers, respectively. For (iii), any admissible cover satisfies
		$$
		\sum_j \ell(Q_j)^\delta\geq
		\left(\sum_j \ell(Q_j)^n\right)^{\delta/n}\geq \ell(Q)^\delta.
		$$
		Choose a dyadic scale $d$ with $\ell(Q)\leq d<2\ell(Q)$. Take all cubes of the dyadic grid of side length $d$ meeting $2Q$. Their number is bounded in terms of $n$,
		and the interior of their union contains $Q$. Part (iv) follows
		from $B(a,s)\subset Q(a,2s)$ and passage to the limit as $s\downarrow0$.
		For a null set, the interior of the union of any admissible cover
		of cost less than $\varepsilon$ is an open superset of content less
		than $\varepsilon$.
\end{proof}
	
	Let $\mathcal H_{\infty}^{\delta}$ denote the spherical Hausdorff
	content defined by ball coverings with cost $\sum_j r_j^{\delta}$.
	The two contents are comparable on all sets
	\cite{YY2008,Fang2025}. Indeed, each dyadic cube is contained in
	a ball of comparable radius. Conversely, Lemma~\ref{lem:content}(iv)
	and countable subadditivity bound the modified content of any set
	by a constant times the cost of each ball cover.
	Combining this comparability with Lemma~\ref{lem:content}(iii), we obtain
	$$\inf_c\frac{1}{\mathrm H_{\infty}^{\delta}(Q)}
	\int_Q|f-c|d\mathrm H_{\infty}^{\delta}\approx
	\inf_c\frac{1}{\ell(Q)^{\delta}}
	\int_Q|f-c|d\mathcal H_{\infty}^{\delta}.$$
	The comparisons constants are independent of $f$ and $Q$. Thus the
	two contents have the same null sets and determine the same
	quasicontinuous functions. All arguments below are formulated for
	the modified dyadic content. In particular, no subadditivity of
	the Choquet integral for spherical content is needed. The seminorms
	defined using open or closed cubes are equivalent. Indeed,
	$$Q^{\circ}(a,r)\subset Q(a,r)\subset Q^{\circ}(a,2r).$$
	The three contents are comparable to $r^{\delta}$ by (iii) and
	$Q(a,r/2)\subset Q^{\circ}(a,r)$. The two comparisons can both be derived by first establishing monotonicity for any given constant, then proceeding to take the corresponding infimum and supremum.
	The logarithmic
	weight in Theorem~\ref{thm:main} is also stable under this change:
	doubling $r$ changes $|\ln r|$ by at most $\ln2$, whereas
	$\ln(2+|a|)\geq\ln2$.

The following Lemma \ref{lem:choquet-subadd}(i) and Lemma \ref{lem:choquet-subadd}(ii) come from \cite[Proposition~2.6(3)]{CS2024} and \cite[Lemma 3.1]{Fang2026}, respectively.
\begin{lemma}\label{lem:choquet-subadd}
		Let $\delta\in(0,n]$ and $E\subset\mathbb{R}^n$.
		\begin{enumerate}
			\item[\rm (i)] If $f$ and $g$ are nonnegative functions, then
			$$\int_E(f+g)d\mathrm H_{\infty}^{\delta}
			\leq\int_Efd\mathrm H_{\infty}^{\delta}
			+\int_Egd\mathrm H_{\infty}^{\delta}.$$
			\item[\rm (ii)]
			Let $E$ have finite $\mathrm H_{\infty}^{\delta}$-content
			and let $f:E\to[-\infty,\infty]$ have a well-defined signed
			Choquet integral. For every $c\in\mathbb{R}$,
			$$\int_E(f+c)d\mathrm H_{\infty}^{\delta}
			=\int_Efd\mathrm H_{\infty}^{\delta}
			+c\mathrm H_{\infty}^{\delta}(E).$$
		\end{enumerate}
	\end{lemma}
%\begin{proof}
%	For (i), apply the cited result to the zero extensions from $E$.
%		For (ii), put $h=\mathrm H_{\infty}^{\delta}(E)$ and
%		$D(s)=\mathrm H_{\infty}^{\delta}(\{x\in E:f(x)>s\})$.
%		By the substitution $s=t-c$, we have
%		$$
%		\int_E(f+c)\,d\mathrm H_{\infty}^{\delta}
%		=\int_{-c}^\infty D(s)\,ds+\int_{-\infty}^{-c}(D(s)-h)\,ds.
%		$$
%		Moving the splitting point from $0$ to $-c$ adds $ch$ to the
%		original integral. Only a bounded interval is affected and
%		$0\leq D\leq h<\infty$, so the identity also holds for a
%		well-defined infinite integral.
%	\end{proof}
	
	For nonnegative functions and the usual dyadic content, see \cite[Lemma~2.3 and Theorem~2.4]{BCR2025}.
	For real-valued functions, we find that
	\cite[(2.3) and Proposition~2.5]{HZZ2026} use an average normalized
	by the sum of the contents of the nonnegative and negative regions.
	In the present paper, we define the average as the signed Choquet integral divided by the
	content of the whole cube. We give the local comparison for this choice.
	
	\begin{lemma}\label{lem:choquet-average}
		Suppose $f$ is absolutely Choquet integrable on a cube $Q$.
		Then its signed Choquet integral on $Q$ is finite.
		For every $c\in\mathbb{R}$,
		$$|f_Q-c|\leq\frac1{\mathrm H_{\infty}^{\delta}(Q)}
		\int_Q|f-c|d\mathrm H_{\infty}^{\delta}$$
		and
		$$\frac1{\mathrm H_{\infty}^{\delta}(Q)}
		\int_Q|f-f_Q|d\mathrm H_{\infty}^{\delta}
		\leq\frac2{\mathrm H_{\infty}^{\delta}(Q)}
		\int_Q|f-c|d\mathrm H_{\infty}^{\delta}.$$
	\end{lemma}
	
	\begin{proof}
		Take all level sets relative
		to $Q$. If $\int_Q|u|d\mathrm H_{\infty}^{\delta}<\infty$, then for $t>0$,
		$$0\leq\mathrm H_{\infty}^{\delta}(Q)-\mathrm H_{\infty}^{\delta}(\{u>-t\})\leq \mathrm H_{\infty}^{\delta}(\{u\leq-t\})
		\leq\mathrm H_{\infty}^{\delta}(\{|u|\geq t\}).$$
		For $0<s<t$, the last content lies between $\mathrm H_{\infty}^{\delta}(\{|u|>t\})$
		and $\mathrm H_{\infty}^{\delta}(\{|u|>s\})$. Thus it agrees with $\mathrm H_{\infty}^{\delta}(\{|u|>t\})$ at
		each continuity point of the nonincreasing distribution function,
		hence for almost every $t$. It follows that
		\begin{align*}
			\int_{-\infty}^0(\mathrm H_{\infty}^{\delta}(Q)-\mathrm H_{\infty}^{\delta}(\{u>s\}))ds
			\leq\int_0^\infty\mathrm H_{\infty}^{\delta}(\{|u|\geq t\})dt
			=\int_Q|u|d\mathrm H_{\infty}^{\delta}.
		\end{align*}
		The positive term in Definition~\ref{def:signed-choquet} is also
		between zero and $\int_Q|u|d\mathrm H_{\infty}^{\delta}$. Hence the signed integral is finite and
		$$\left|\int_Qud\mathrm H_{\infty}^{\delta}\right|\leq\int_Q|u|d\mathrm H_{\infty}^{\delta}.$$
		By Lemma~\ref{lem:choquet-subadd}(i), $f-c$ is absolutely integrable.
		Part (ii) of the same lemma now gives
		$$|f_Q-c|=\frac1{\mathrm H_{\infty}^{\delta}(Q)}\left|\int_Q(f-c)d\mathrm H_{\infty}^{\delta}\right|
		\leq\frac1{\mathrm H_{\infty}^{\delta}(Q)}\int_Q|f-c|d\mathrm H_{\infty}^{\delta}.$$
		Integrating $|f-f_Q|\leq|f-c|+|c-f_Q|$ and using this bound
		proves the second inequality.
	\end{proof}
	
	\begin{remark}\label{rem:centered-osc}
		If $f$ is $\mathrm H_{\infty}^{\delta}$-quasicontinuous and locally
		absolutely Choquet integrable, Lemma~\ref{lem:choquet-average} shows
		$f\in\mathrm{BMO}(\mathrm H_{\infty}^{\delta})$ if and only if
		the following centered-oscillation quantity is finite:
		$$\sup_{Q}\frac{1}{\mathrm H_{\infty}^{\delta}(Q)}
		\int_{Q}|f-f_{Q}|d\mathrm H_{\infty}^{\delta}<\infty.$$
		Moreover,
		$$\|f\|_{\mathrm{BMO}(\mathrm H_{\infty}^{\delta})}\leq\sup_{Q}\frac{1}{\mathrm H_{\infty}^{\delta}(Q)}\int_{Q}|f-f_{Q}|d\mathrm H_{\infty}^{\delta}\leq2\|f\|_{\mathrm{BMO}(\mathrm H_{\infty}^{\delta})}.$$
	\end{remark}
	
	The next lemma compares Choquet averages over nested cubes. Its
	geometric structure is related to the argument of Nakai and Yabuta
	\cite[Lemma~2.3]{NY1985}; the proof below supplies the changes required
	for averages defined by Hausdorff content.
	
	\begin{lemma}\label{lem:nested-cubes}
		Let $f$ be locally absolutely Choquet integrable. Assume that
 $Q(a,r)\subset Q(a_0,r_0)$. For $s>0$, set
		$$\rho(f,s):=\sup_{\substack{b\in\mathbb{R}^n\\0<t\leq s}}
		\frac{1}{\mathrm H_{\infty}^{\delta}(Q(b,t))}\int_{Q(b,t)}
		|f-f_{Q(b,t)}|d\mathrm H_{\infty}^{\delta}.$$
		Then there is a constant $C=C(n,\delta)>0$ such that
		$$|f_{Q(a,r)}-f_{Q(a_0,r_0)}|
		\leq C\int_r^{2r_0}\frac{\rho(f,t)}{t}dt.$$
	\end{lemma}
	\begin{proof}
		The estimate is immediate if the integral is infinite or $r=r_0$.
		Otherwise, choose
		$N\in\mathbb{N}$ so that
		$2^{-N}r_0\leq r<2^{1-N}r_0$. Put $r_k=2^{-k}r_0$ for
		$0\leq k<N$ and $r_N=r$.
		For $1\leq k\leq N$, let
		$$a_k=a+\frac{r_k-r}{r_0-r}(a_0-a).$$
		This formula also holds for the prescribed center $a_0$, and $a_N=a$.
		The inclusion of the original cubes implies
		$|a^{(i)}-a_0^{(i)}|\leq(r_0-r)/2$ for each coordinate, and
		therefore
		$$|a_{k+1}^{(i)}-a_k^{(i)}|
		=\frac{r_k-r_{k+1}}{r_0-r}|a^{(i)}-a_0^{(i)}|
		\leq\frac{r_k-r_{k+1}}{2}.$$
		It follows that the cubes form a nested chain:
		$Q(a_{k+1},r_{k+1})\subset Q(a_k,r_k)$.
		Let $Q_k=Q(a_k,r_k)$.
		By  Lemma~\ref{lem:content}(iii) and $r_k/r_{k+1}\leq2$, we have
		$$\frac{\mathrm H_{\infty}^{\delta}(Q_k)}{\mathrm H_{\infty}^{\delta}(Q_{k+1})}
		\leq\frac{2^{\delta}C(n,\delta)}{c(n,\delta)}.$$
		The translation identity from Lemma~\ref{lem:choquet-subadd}(ii), together
		with the integral estimate established in
		Lemma~\ref{lem:choquet-average}, gives
		\begin{align*}
			|f_{Q_{k+1}}-f_{Q_k}|&=\frac{1}{\mathrm H_{\infty}^{\delta}(Q_{k+1})}\left|\int_{Q_{k+1}}(f-f_{Q_k})d\mathrm H_{\infty}^{\delta}\right|\\
			&\leq\frac{1}{\mathrm H_{\infty}^{\delta}(Q_{k+1})}\int_{Q_{k+1}}|f-f_{Q_k}|d\mathrm H_{\infty}^{\delta}\\
			&\leq\frac{\mathrm H_{\infty}^{\delta}(Q_k)}{\mathrm H_{\infty}^{\delta}(Q_{k+1})}\frac{1}{\mathrm H_{\infty}^{\delta}(Q_k)}\int_{Q_k}|f-f_{Q_k}|d\mathrm H_{\infty}^{\delta}\\
			&\leq\rho(f,r_k)2^{\delta}\frac{C(n,\delta)}{c(n,\delta)}.
		\end{align*}
		The function $t\mapsto\rho(f,t)$ is nondecreasing.
		The intervals $[r_k,2r_k]$, $0\leq k<N$, have disjoint interiors
		and lie in $[r,2r_0]$. Consequently,
		\begin{align*}
			|f_{Q(a,r)}-f_{Q(a_0,r_0)}|&\leq\sum_{k=0}^{N-1}|f_{Q_{k+1}}-f_{Q_k}|\\
			&\leq\frac{2^{\delta}C(n,\delta)}{c(n,\delta)}\sum_{k=0}^{N-1}\rho(f,r_k)\\
			&\leq\frac{2^{\delta}C(n,\delta)}{c(n,\delta)\ln2}\sum_{k=0}^{N-1}\int_{r_k}^{2r_k}\frac{\rho(f,t)}{t}dt\\
			&\leq\frac{2^{\delta}C(n,\delta)}{c(n,\delta)\ln2}\int_{r}^{2r_0}\frac{\rho(f,t)}{t}dt.
		\end{align*}
		This ends the proof of Lemma~\ref{lem:nested-cubes}.
	\end{proof}
	The next estimate adapts Nakai and Yabuta
	\cite[Lemma~3.1]{NY1985} to Choquet averages.
	\begin{lemma}\label{lem:average-growth}
		Let $f\in\mathrm{BMO}(\mathrm H_{\infty}^{\delta})$.
		Then for some $C=C(n,\delta)>0$,
		$$|f_{Q(a,r)}|\leq C(|f_{Q(0,1)}|+\|f\|_{\mathrm{BMO}(\mathrm H_{\infty}^{\delta})})(\Phi_*(r)+\Phi^*(r)+\Phi^*(|a|)).$$
		Here $\Phi^*(s)=\ln(\max\{2,s\})$, $\Phi_*(0)=\ln2$ and $\Phi_*(s)=\ln2+\max\{0,-\ln s\}$ with $s>0$.
	\end{lemma}
	\begin{proof}
	Set $R=\max\{1,r+2|a|\}$. Both $Q(a,r)$ and $Q(0,1)$ are
		contained in $Q(0,R)$. By Remark~\ref{rem:centered-osc},
		$\rho(f,t)\leq2\|f\|_{\mathrm{BMO}(\mathrm H_{\infty}^{\delta})}$.
		Applying Lemma~\ref{lem:nested-cubes} twice yields
		\begin{align*}
			|f_{Q(a,r)}-f_{Q(0,1)}|
			&\leq C\|f\|_{\mathrm{BMO}(\mathrm H_{\infty}^{\delta})}
			\left(\ln\frac{2R}{r}+\ln(2R)\right)\\
			&\leq C'\|f\|_{\mathrm{BMO}(\mathrm H_{\infty}^{\delta})}
			(|\ln r|+\ln(2+|a|)).
		\end{align*}
		Here $R\leq(1+r)(1+2|a|)$. Moreover,
		$$|\ln r|+\ln(2+|a|)\approx\Phi_*(r)+\Phi^*(r)+\Phi^*(|a|).$$
		Adding $|f_{Q(0,1)}|$ to the bound for the difference of the two
		averages and using this comparison proves Lemma~\ref{lem:average-growth}.
	\end{proof}
	
	\section{Proof of sufficiency in Theorem~\ref{thm:main}}\label{s3}
	
	The following product estimate separates the oscillation of $f$ from
	the growth of its Choquet averages. For
	$f\in\mathrm{BMO}(\mathrm H_{\infty}^{\delta})$ and
	$g\in L^{\infty}(\mathrm H_{\infty}^{\delta})$, define
	$$F(f,g):=\sup_{Q}|f_{Q}|\frac{1}{\mathrm H_{\infty}^{\delta}(Q)}
	\int_{Q}|g-g_{Q}|d\mathrm H_{\infty}^{\delta}.$$
	This is well defined even when $g$ is not quasicontinuous.
	Indeed, essential boundedness gives absolute Choquet integrability
	on each cube, so Lemma~\ref{lem:choquet-average} applies.
	
	\begin{lemma}\label{lem:product-suff}
		Suppose $f\in\mathrm{BMO}(\mathrm H_{\infty}^{\delta})$ and
		$g\in L^{\infty}(\mathrm H_{\infty}^{\delta})$. If $g$ is
		$\mathrm H_{\infty}^{\delta}$-quasicontinuous and $F(f,g)<\infty$, then
		$fg\in\mathrm{BMO}(\mathrm H_{\infty}^{\delta})$.
	\end{lemma}
	
	\begin{proof}
		By the definition of the essential supremum, for every integer $j\geq1$,
		$$\mathrm H_{\infty}^{\delta}(
		\{x\in\mathbb{R}^n:|g(x)|>\|g\|_{L^{\infty}(\mathrm H_{\infty}^{\delta})}+1/j\})=0.$$
		Taking the union of these sets over $j$ gives
		$|g|\leq\|g\|_{L^{\infty}(\mathrm H_{\infty}^{\delta})}$ outside a set of zero content.
		For each cube $Q$, use $f_Qg_Q$ as a constant in the oscillation
		of $fg$. Then
		$$|fg-f_Qg_Q|\leq|g||f-f_Q|+|f_Q||g-g_Q|.$$
		Applying Lemmas~\ref{lem:choquet-subadd}(i) and~\ref{lem:choquet-average} to the preceding inequality yields
		$$\frac1{\mathrm H_{\infty}^{\delta}(Q)}
		\int_Q|fg-f_Qg_Q|d\mathrm H_{\infty}^{\delta}
		\leq2\|g\|_{L^{\infty}(\mathrm H_{\infty}^{\delta})}\|f\|_{\mathrm{BMO}(\mathrm H_{\infty}^{\delta})}+F(f,g).$$
		It remains to check quasicontinuity and local integrability.
		Given $\varepsilon>0$, choose
		open exceptional sets for $f$ and $g$, each of content less than
		$\varepsilon/2$. Their union has content less than $\varepsilon$,
		and $fg$ is continuous on its complement. In addition, the bound
		$|g|\leq\|g\|_{L^{\infty}(\mathrm H_{\infty}^{\delta})}$ outside a null set and monotonicity of the Choquet integral imply
		$$\int_Q|fg|d\mathrm H_{\infty}^{\delta}
		\leq\|g\|_{L^{\infty}(\mathrm H_{\infty}^{\delta})}\int_Q|f|d\mathrm H_{\infty}^{\delta}$$
		for every cube $Q$. Consequently, $fg$ is locally absolutely Choquet integrable.
	\end{proof}
	
	\begin{proof}[\normalfont\bfseries Proof of sufficiency in Theorem~\ref{thm:main}.]
		Suppose $g$ satisfies the three conditions in Theorem~\ref{thm:main}.
		Fix $f\in\mathrm{BMO}(\mathrm H_{\infty}^{\delta})$.
		From Lemma~\ref{lem:choquet-average} with $c=0$, it follows that
		$|f_{Q_*}|\leq\|f\|_*/\mathrm H_{\infty}^{\delta}(Q_*)$.
		By Lemma~\ref{lem:average-growth} and the comparison at the end of
		its proof, we have
		$$|f_Q|\leq C\lf(|\ln r|+\ln(2+|a|)\r)\|f\|_*.$$
		Recall that
		\begin{align}\label{Ag}
			A(g)=\sup_{Q(a,r)}(|\ln r|+\ln(2+|a|))
			\inf_{c\in\mathbb{R}}\frac{1}{\mathrm H_{\infty}^{\delta}(Q(a,r))}
			\int_{Q(a,r)}|g-c|d\mathrm H_{\infty}^{\delta}<\infty.
		\end{align}
		Lemma~\ref{lem:choquet-average} and \eqref{Ag} yield
		$$\frac1{\mathrm H_{\infty}^{\delta}(Q)}
		\int_Q|g-g_Q|d\mathrm H_{\infty}^{\delta}
		\leq\frac{2A(g)}{|\ln r|+\ln(2+|a|)}.$$
		Multiplying the estimates for $|f_Q|$ and the mean oscillation of $g$ about $g_Q$ and taking the supremum over $Q$ gives
		$F(f,g)\leq C A(g)\|f\|_*$. From this and Lemma~\ref{lem:product-suff}, it follows that
		$fg\in\mathrm{BMO}(\mathrm H_{\infty}^{\delta})$.
		Adding the estimate for the integral on $Q_*$ to the oscillation
		bound in its proof gives
		$$\|fg\|_*\leq C(\|g\|_{L^{\infty}(\mathrm H_{\infty}^{\delta})}
		+A(g))\|f\|_*.$$
		This estimate shows that $M_g$ is bounded with respect to $\|\cdot\|_*$ and thus proves sufficiency in Theorem~\ref{thm:main}.
	\end{proof}
	
	\section{Proof of necessity in Theorem~\ref{thm:main}}\label{s4}
	
	We prove the reverse implication using the boundedness of the multiplication operator, logarithmic test functions, and a product estimate controlling multiplier oscillation.
	
	\begin{lemma}\label{lem:minimizer}
		Let $f$ be locally absolutely Choquet integrable. For each cube $Q$ let
		$$M_Q(f)=\frac{1}{\mathrm H_{\infty}^{\delta}(Q)}
		\inf_{c\in\mathbb{R}}\int_Q|f-c|d\mathrm H_{\infty}^{\delta}.$$
		The infimum is attained by some constant $c_Q(f)\in\mathbb{R}$.
		The functional $M_Q$ is a seminorm on the functions absolutely
		Choquet integrable on $Q$. In particular,
		$$|M_Q(u)-M_Q(v)|\leq M_Q(u-v)
		\leq\frac1{\mathrm H_{\infty}^{\delta}(Q)}
		\int_Q|u-v|d\mathrm H_{\infty}^{\delta}.$$
	\end{lemma}
	
	\begin{proof}
		For any $c,d\in\mathbb{R}$, by the triangle inequality and
		Lemma~\ref{lem:choquet-subadd}(i), we see that
		$$\left|
		\frac{1}{\mathrm H_{\infty}^{\delta}(Q)}\int_Q|f-c|d\mathrm H_{\infty}^{\delta}
		-\frac{1}{\mathrm H_{\infty}^{\delta}(Q)}\int_Q|f-d|d\mathrm H_{\infty}^{\delta}
		\right|\leq|c-d|.$$
		Moreover, the fact that $|c|\leq|f-c|+|f|$ implies
		$$\frac{1}{\mathrm H_{\infty}^{\delta}(Q)}\int_Q|f-c|d\mathrm H_{\infty}^{\delta}
		\geq|c|-\frac{1}{\mathrm H_{\infty}^{\delta}(Q)}
		\int_Q|f|d\mathrm H_{\infty}^{\delta}.$$
		Thus the normalized integral of $|f-c|$ is continuous in $c$ and
		tends to infinity as $|c|\to\infty$. It therefore attains its minimum.
		For $\lambda\ne0$, changing the minimizing constant from $c$ to
		$\lambda c$ yields $M_Q(\lambda u)=|\lambda|M_Q(u)$.
		The identity is immediate for $\lambda=0$. Using $c_Q(u)+c_Q(v)$
		as a competitor for $u+v$ and applying
		Lemma~\ref{lem:choquet-subadd}(i), we obtain
		$$M_Q(u+v)\leq M_Q(u)+M_Q(v).$$
		The reverse triangle inequality for this seminorm and the choice
		of zero as a competitor for $u-v$ give the asserted bounds.
	\end{proof}
	
	\begin{lemma}\label{lem:local-integral}
		For each cube $Q$, there is a constant $C_Q$ for which
		$\int_Q|f|d\mathrm H_{\infty}^{\delta}\leq C_Q\|f\|_*$
		for all $f\in\mathrm{BMO}(\mathrm H_{\infty}^{\delta})$.
	\end{lemma}
	
\begin{proof}
By Lemma~\ref{lem:choquet-average} and Lemma~\ref{lem:average-growth},
		we obtain $|f_{Q_*}|\leq\frac{1}{\mathrm H_{\infty}^{\delta}(Q_*)}\|f\|_*$ and $|f_Q|\leq C'_Q\|f\|_*$.
		Consequently,
		$$\int_Q|f|d\mathrm H_{\infty}^{\delta}\leq\int_Q|f-f_Q|d\mathrm H_{\infty}^{\delta}+\mathrm H_{\infty}^{\delta}(Q)|f_Q|
		\leq\mathrm H_{\infty}^{\delta}(Q)(2+C'_Q)\|f\|_*.$$
\end{proof}
	
\begin{lemma}\label{lem:banach}
Equip $\mathrm{BMO}(\mathrm H_{\infty}^{\delta})$ with the norm $\|\cdot\|_*$
defined in \eqref{f-fqq}.
After identifying functions that agree $\mathrm H_{\infty}^{\delta}$-a.e.,
we obtain a Banach space under this norm.
\end{lemma}
\begin{proof}
Finite linear combinations preserve quasicontinuity by taking unions of exceptional open sets. Lemmas~\ref{lem:choquet-subadd}(i) and~\ref{lem:minimizer} show that $\|\cdot\|_*$ is a seminorm.
By Lemma~\ref{lem:local-integral}, we have
$$\int_Q|u|d\mathrm H_{\infty}^{\delta}
		\leq C_Q\|u\|_*$$
 for every fixed cube $Q$. If $\|u\|_*=0$, the estimate applied to $Q(0,2m)$ for every
positive integer $m$ shows that $u=0$ outside a set of zero
$\mathrm H_{\infty}^{\delta}$-content. Thus $\|\cdot\|_*$ is a norm
on the stated equivalence classes.
		
Let $(u_j)$ be Cauchy in $\|\cdot\|_*$ and set $U_m=Q^\circ(0,2m)$.
Lemma~\ref{lem:local-integral} makes $(u_j)$ Cauchy in
$L^1(U_m;\mathrm H_{\infty}^{\delta})$ for each $m$. The content
is strongly subadditive and continuous from below, so
		\cite[Theorem~2.8]{CS2024} gives a quasicontinuous local limit $v_m$.
		For $k>m$, restriction to $U_m$ does not increase the integral
		of an absolute difference. Uniqueness of the limit on $U_m$ gives
		$v_k=v_m$ there outside a null set.
		
		Let $\mathcal{N}$ be the union of the exceptional sets over all pairs $k>m$.
		It has zero content. Define $u(x)=v_m(x)$ when $x\in U_m\setminus \mathcal{N}$
		and put $u=0$ on $\mathcal{N}$. Given $\varepsilon>0$, cover $\mathcal{N}$ by an open set
		of content less than $\varepsilon/2$. For each $m$ choose an open
		exceptional set in $U_m$ of content less than $2^{-m-1}\varepsilon$
		off which $v_m$ is continuous. The union of all these open sets
		has content less than $\varepsilon$. On its complement $u$ is
		continuous locally in every $U_m$, hence continuous there.
		Every closed test cube $Q$ lies in some $U_m$, so
		$$\lim_{j\to\infty}\int_Q|u_j-u|d\mathrm H_{\infty}^{\delta}=0.$$
		
		To pass to the full norm, use Lemma~\ref{lem:minimizer} and the bound
		\begin{align*}
			\left|\int_{Q_*}|v|d\mathrm H_{\infty}^{\delta}
			-\int_{Q_*}|w|d\mathrm H_{\infty}^{\delta}\right|
			&\leq\int_{Q_*}|v-w|d\mathrm H_{\infty}^{\delta},
		\end{align*}
		which follows by applying Lemma~\ref{lem:choquet-subadd}(i)
		in both directions. Given $\varepsilon>0$, choose
		$N$ such that $\|u_j-u_k\|_*<\varepsilon$ if $j,k\geq N$.
		For a fixed $j\geq N$ and a fixed $Q$, let $k\to\infty$
		in the inequality
		$$\int_{Q_*}|u_j-u_k|d\mathrm H_{\infty}^{\delta}+M_Q(u_j-u_k)<\varepsilon.$$
		Passing to the limit by local Choquet $L^1$ convergence gives the
		same estimate with $u$ in place of $u_k$ and a non-strict
		inequality. Taking the supremum over $Q$ shows that
		$\|u_j-u\|_*\leq\varepsilon$. In particular,
		$u\in\mathrm{BMO}(\mathrm H_{\infty}^{\delta})$, and the space is
		complete.
	\end{proof}
	
	\begin{lemma}\label{lem:closed-graph}
		If $g$ is a pointwise multiplier on $\mathrm{BMO}(\mathrm H_{\infty}^{\delta})$,
		then $M_g(f)=fg$ is a bounded operator on this space with respect
		to the norm $\|\cdot\|_*$ of Lemma~\ref{lem:banach}.
	\end{lemma}
	
	\begin{proof}
		Suppose that $u_j\to u$ and $v_j\to v$ in $\|\cdot\|_*$. Put
		$Q_m=Q(0,2m)$. By Lemma~\ref{lem:local-integral}, we can select a
		subsequence $(j_m)$ with $j_{m+1}>j_m$ such that
		$$\int_{Q_m}|u_{j_m}-u|d\mathrm H_{\infty}^{\delta}+
		\int_{Q_m}|v_{j_m}-v|d\mathrm H_{\infty}^{\delta}\leq2^{-3m}.$$
		Let $E_m$ be the union of the subsets of $Q_m$ on which either
		$|u_{j_m}-u|$ or $|v_{j_m}-v|$ exceeds $2^{-m}$. The Choquet
		Chebyshev inequality gives
		$\mathrm H_{\infty}^{\delta}(E_m)\leq2^{-2m}$.
		For every $N\geq1$, by countable subadditivity, we have
		$$\mathrm H_{\infty}^{\delta}(\limsup_m E_m)
		\leq\sum_{m\geq N}2^{-2m}.$$
		Letting $N\to\infty$ shows that the limsup has zero content.
		Every point outside it belongs to $Q_m\setminus E_m$ for all
		sufficiently large $m$. Thus both subsequences converge pointwise
		there. If $f_j\to f$ and $gf_j\to h$ in $\|\cdot\|_*$, apply this
		argument to representatives $u_j=f_j$ and $v_j=gf_j$.
		Passing to the pointwise limits gives $h=gf$ outside a null set.
		Thus the graph of $M_g$ is closed. The closed
		graph theorem, together with Lemma~\ref{lem:banach}, proves that
		$M_g$ is bounded.
	\end{proof}
	
	\begin{lemma}\label{lem:multiplier-bounded}
		If $g$ is a pointwise multiplier on $\mathrm{BMO}(\mathrm H_{\infty}^{\delta})$, then $g\in L^{\infty}(\mathrm H_{\infty}^{\delta})$. Moreover,
		$$\|g\|_{L^{\infty}(\mathrm H_{\infty}^{\delta})}\leq\|M_g\|.$$
	\end{lemma}
	
	\begin{proof}
		By Lemma~\ref{lem:closed-graph}, we find that $\|M_g\|<\infty$.
		As the constant function $1$ belongs to
		$\mathrm{BMO}(\mathrm H_{\infty}^{\delta})$, iteration gives
		$\|g^k\|_*=\|M_g^k1\|_*\leq\|M_g\|^k\|1\|_*$ for each integer $k\geq1$.
		For each fixed cube $Q$, Lemma~\ref{lem:local-integral} gives a constant $C_Q$,
		independent of $k$, such that
		$\int_Q|g|^kd\mathrm H_{\infty}^{\delta}\leq C_Q\|g^k\|_*$.
		For $t>\|M_g\|$, the Chebyshev inequality gives
		$$\mathrm H_{\infty}^{\delta}(\{x\in Q:|g(x)|>t\})
		\leq C_Q\|1\|_*\left(\frac{\|M_g\|}{t}\right)^k.$$
		Fix $Q$ and $t>\|M_g\|$, and let $k\to\infty$. The set on the left
		must have zero content. Taking $Q=Q(0,2m)$ and $t=\|M_g\|+1/j$ for all positive integers
		$m$ and $j$, we obtain by countable subadditivity that
		$\mathrm H_{\infty}^{\delta}(\{|g|>\|M_g\|\})=0$.
	\end{proof}
	
	We next construct two test functions adapted to the logarithmic weight
	in Theorem~\ref{thm:main}. They play the role of the classical logarithmic
	tests in Nakai and Yabuta \cite[Lemma~2.4]{NY1985}; their uniform
	Choquet-BMO bounds are proved here using the content estimates above.
	
	\begin{lemma}\label{lem:test-functions}
		Let $\Phi^*$ and $\Phi_*$ be as in Lemma~\ref{lem:average-growth}. Then
		$\Phi^*(|\cdot|)\in\mathrm{BMO}(\mathrm H_{\infty}^{\delta})$.
		For every $b\in\mathbb{R}^n$, the function
		$f_b(x)=\Phi_*(|x-b|)$ belongs to the same space and
		$$\sup_{b\in\mathbb{R}^n}\|f_b\|_*<\infty.$$
	\end{lemma}
	
	\begin{proof}
		Both profiles $\Phi\in\{\Phi_*,\Phi^*\}$ satisfy
		$$|\Phi(s)-\Phi(t)|\leq|\ln s-\ln t|\qquad(s,t>0),$$
		because the maps $u\mapsto\Phi^*(e^u)=\max\{\ln2,u\}$ and
		$u\mapsto\Phi_*(e^u)=\ln2+\max\{0,-u\}$ are both $1$-Lipschitz. Fix $b\in\mathbb{R}^n$ and
		$Q=Q(a,r)$, and set $m=\max_{x\in Q}|x-b|>0$.
		For either profile and $x\in Q\setminus\{b\}$, we have
		$$|\Phi(|x-b|)-\Phi(m)|\leq\ln\frac{m}{|x-b|}.$$
		Thus the level set where the difference exceeds $t>0$ lies in
		$Q\cap B(b,me^{-t})$ up to a singleton. If $t>\ln2$ and this
		intersection is nonempty, the triangle inequality gives
		$$m\leq\diam(Q)+me^{-t}\quad\text{and}\quad m\leq2r\sqrt{n}.$$
		By Lemma~\ref{lem:content}(iii) and (iv), we obtain
		$$\mathrm H_{\infty}^{\delta}(Q\cap B(b,me^{-t}))
		\leq Ce^{-\delta t}\mathrm H_{\infty}^{\delta}(Q).$$
		The same estimate holds for an empty intersection. For $0<t\leq\ln2$,
		we use the content of $Q$ itself. Integration in $t$ gives
		$$\frac1{\mathrm H_{\infty}^{\delta}(Q)}
		\int_Q|\Phi(|x-b|)-\Phi(m)|d\mathrm H_{\infty}^{\delta}
		\leq\ln2+C\int_{\ln2}^{\infty}e^{-\delta t}dt.$$
		The bound is independent of $Q$ and $b$. It also implies local
		absolute integrability because $\Phi(m)$ is finite on each fixed cube.
		For $\Phi^*$, take $b=0$. The resulting function is continuous on $\mathbb R^n$ and bounded on $Q_*$. For $\Phi_*$, deleting an arbitrarily small ball
		about $b$ gives quasicontinuity by Lemma~\ref{lem:content}(iv).
		Finally, for $t>0$ the set $\{f_b>\ln2+t\}$ lies in $B(b,e^{-t})$.
		Consequently,
		$$\int_{Q_*}|f_b|d\mathrm H_{\infty}^{\delta}
		\leq(\ln2)\mathrm H_{\infty}^{\delta}(Q_*)+\int_0^\infty\mathrm H_{\infty}^{\delta}(B(b,e^{-t}))dt
		\leq(\ln2)\mathrm H_{\infty}^{\delta}(Q_*)+\frac{C}{\delta}.$$
		Thus $\sup_{b\in\mathbb{R}^n}\|f_b\|_*<\infty$.
	\end{proof}
	
	\begin{lemma}\label{lem:product-nec}
		Let $f\in\mathrm{BMO}(\mathrm H_{\infty}^{\delta})$ and
		$g\in L^{\infty}(\mathrm H_{\infty}^{\delta})$. If $fg\in\mathrm{BMO}(\mathrm H_{\infty}^{\delta})$, then
		$$F(f,g)\leq2\|fg\|_{\mathrm{BMO}(\mathrm H_{\infty}^{\delta})}
		+4\|g\|_{L^\infty(\mathrm H_{\infty}^{\delta})}\|f\|_{\mathrm{BMO}(\mathrm H_{\infty}^{\delta})}.$$
	\end{lemma}
	
	\begin{proof}
		For each $Q$, Lemma~\ref{lem:minimizer} applies to $g$, $fg$
		and $(f_Q-f)g$, all of which are absolutely integrable on $Q$.
		In particular, $M_Q(f_Qg)=|f_Q|M_Q(g)$ even if $f_Q<0$.
		Using Lemma~\ref{lem:choquet-average} twice gives
		$$\begin{aligned}
			\frac{|f_Q|}{\mathrm H_{\infty}^{\delta}(Q)}\int_Q|g-g_Q|d\mathrm H_{\infty}^{\delta}
			&\leq 2|f_Q|M_Q(g)=2M_Q(f_Qg)\\
			&\leq 2M_Q(fg)+2M_Q((f_Q-f)g)\\
			&\leq 2M_Q(fg)+\frac{2}{\mathrm H_{\infty}^{\delta}(Q)}\int_Q|f-f_Q||g|d\mathrm H_{\infty}^{\delta}\\
			&\leq 2M_Q(fg)+4\|g\|_{L^{\infty}(\mathrm H_{\infty}^{\delta})}M_Q(f).
		\end{aligned}$$
		Taking the supremum over $Q$, we conclude that Lemma \ref{lem:product-nec} holds.
	\end{proof}
	
	\begin{proof}[\normalfont\bfseries Proof of necessity in Theorem~\ref{thm:main}.]
		
		Let $g$ be a multiplier of
		$\mathrm{BMO}(\mathrm H_{\infty}^{\delta})$. From Lemma~\ref{lem:multiplier-bounded},
		it follows that $g\in L^{\infty}(\mathrm H_{\infty}^{\delta})$. Taking the
		constant function $f=1$ in the multiplier definition also shows
		that $g$ has an $\mathrm H_{\infty}^{\delta}$-quasicontinuous
		representative. For every
		$f\in\mathrm{BMO}(\mathrm H_{\infty}^{\delta})$, by Lemmas~\ref{lem:closed-graph} and~\ref{lem:product-nec}, we have
		$$F(f,g)\leq C(\|g\|_{L^{\infty}(\mathrm H_{\infty}^{\delta})}
		+\|M_g\|)\|f\|_*.$$
		We apply this estimate to $\Phi^*(|\cdot|)$ and to the family
		$f_b=\Phi_*(|\cdot-b|)$. This, together with Lemmas~\ref{lem:multiplier-bounded} and~\ref{lem:test-functions}, yields
		$$F(\Phi^*(|\cdot|),g)+\sup_{b\in\mathbb{R}^n}F(f_b,g)\leq C\|M_g\|.$$
		
		The following lower bounds adapt the tests in \cite[Remark~3.1]{NY1985}.
		Let $Q=Q(a,r)$ and choose $i$ with $|a_i|=\max_j|a_j|$.
		Fix $\sigma\in\{-1,1\}$ so that $\sigma a_i=|a_i|$.
		The portion of $Q$ on which
		$$|a_i|+r/4\leq\sigma x_i\leq|a_i|+r/2$$
		contains a cube of side length $r/4$. On this cube
		$|x|\geq|a|/\sqrt{n}+r/4$. For $s\geq0$ and $d\geq1$,
		we have $\Phi^*(s)\leq\Phi^*(s/d)+\ln d$ and $\Phi^*(s/d)\geq\ln2$.
		Applying these inequalities with $d=4$ and $d=\sqrt{n}$ gives
		$\Phi^*(|x|)\geq c_n(\Phi^*(r)+\Phi^*(|a|))$ there.
		By Lemma~\ref{lem:content}(iii), the subcube has content comparable
		to that of $Q$. Thus,
		$$\frac{1}{\mathrm H_{\infty}^{\delta}(Q)}\int_Q\Phi^*(|x|)d\mathrm H_{\infty}^{\delta}\geq c(\Phi^*(r)+\Phi^*(|a|)).$$
		Next, $B(a,r/2)\subset Q$, and this ball contains a cube whose
		side length is comparable to $r$. By Lemma~\ref{lem:content}(iii), we obtain
		$\mathrm H_{\infty}^{\delta}(B(a,r/2))
		\geq c\mathrm H_{\infty}^{\delta}(Q)$.
		Removing the singleton $\{a\}$ does not change the content. Since
		$\Phi_*(|x-a|)\geq\Phi_*(r)$ on
		$B(a,r/2)\setminus\{a\}$, we conclude that
		$$\frac{1}{\mathrm H_{\infty}^{\delta}(Q)}\int_Qf_ad\mathrm H_{\infty}^{\delta}\geq c\Phi_*(r).$$
		In the estimate for $F(f_b,g)$, choose $b=a$. Combining this
		choice with the lower bound for the average of $\Phi^*(|x|)$ gives
		$$\sup_{Q(a,r)}
		\frac{\Phi_*(r)+\Phi^*(r)+\Phi^*(|a|)}{\mathrm H_{\infty}^{\delta}(Q(a,r))}
		\int_{Q(a,r)}|g-g_{Q(a,r)}|d\mathrm H_{\infty}^{\delta}\leq C\|M_g\|.$$
		By the definitions of $\Phi_*$ and $\Phi^*$,
		$\Phi_*(r)+\Phi^*(r)\approx1+|\ln r|$ and
		$\Phi^*(|a|)\approx\ln(2+|a|)$. Hence the weight in the
		preceding estimate is comparable to
		$|\ln r|+\ln(2+|a|)$. Finally, use $c=g_Q$ as a competitor in
		the infimum from Theorem~\ref{thm:main} to obtain the required
		bound $A(g)\leq C\|M_g\|$, where $A(g)$ is as in \eqref{Ag}.
		
		Combining this estimate with Lemma~\ref{lem:multiplier-bounded}
		and the upper bound in Section~\ref{s3} gives
		$$\|M_g\|\approx\|g\|_{L^{\infty}(\mathrm H_{\infty}^{\delta})}+A(g),$$
		with constants depending only on $n$ and $\delta$. This completes the proof of Theorem~\ref{thm:main}.
	\end{proof}
	
	\medskip
	
	\noindent\textbf{Author Contributions and Use of Artificial Intelligence.} Mingrui Xu verified the proof of the main theorem and edited the manuscript. Chenglong Fang formulated the problem, proposed the key ideas underlying the proof, and revised the manuscript. Liwen Cao and Zixing Zhuang contributed to discussions of the problem and checked the manuscript. During revision, the authors used AI to help review the mathematical arguments and edit the text.
	
	\medskip
	
	\noindent\textbf{Statements and Declarations.} The authors declare that they have no financial or non-financial conflicts of interest. No data were generated or analyzed in this study.

\makeatletter
\begingroup
\footnotesize
\setlength{\baselineskip}{11pt}
\setlength{\parskip}{0pt}
\def\author#1{}
\def\address#1#2{\par\penalty0\vskip 5pt\noindent
  \begin{minipage}[t]{\linewidth}%
  \footnotesize\setlength{\baselineskip}{11pt}%
  \setlength{\parindent}{1.2em}%
  \indent{\scshape #2}\par}
\def\email#1#2{\indent\emailaddrname:\space{\ttfamily #2}\par
  \end{minipage}\par}
\addresses
\endgroup
\global\let\addresses\@empty
\makeatother
\end{document}